\documentclass[11pt]{article}
\usepackage[letterpaper,margin=1.05in]{geometry}
\usepackage[utf8]{inputenc}
\usepackage{amsfonts,amssymb,amsmath}
\usepackage{ stmaryrd }
\usepackage[utf8]{inputenc}
\usepackage[T1]{fontenc}
\usepackage{lmodern}
\usepackage{graphicx}
\usepackage{amsthm}
\usepackage{amsmath}
\usepackage{breqn}
\usepackage[shortlabels]{enumitem}
\usepackage{xcolor}
\usepackage{transparent}

\usepackage{xcolor}

\usepackage{biblatex} 
\numberwithin{equation}{section}

\newtheorem{theorem}{Theorem}[section]

\newtheorem{remark}[theorem]{Remark}
\newtheorem{proposition}[theorem]{Proposition}

\newtheorem{lemma}[theorem]{Lemma}

\def\N{\mathbb{N}} 
\def\Z{\mathbb{Z}} 
\def\R{\mathbb{R}} 
\def\D{\mathbb{D}} 
\def\S{\mathbb{S}} 
\def\E{\mathcal{E}}
\def\X{\mathcal{X}}
\def\d{\,\mathrm d}

\def\supp{\text{Supp}}
\title{Area formula and uniqueness for non-compact curve shortening flow}
\author{Žan Bajuk}
\date{}

\begin{document}

\maketitle


\begin{abstract}
    In this paper we prove an area formula for non-intersecting non-compact curves evolving by the curve shortening flow. We show that given an initial region of finite area enclosed by $N$ disjoint non-compact uniformly-proper embedded curves, then the area of the enclosed region follows the formula $A_0 + (N-2)\pi t$. The special cases of the formula when $N=1$ and $N=2$ allow us to fully resolve the uniqueness and maximal-time existence of non-compact uniformly-proper curve shortening flow.
\end{abstract}

\smallskip

{\small

\smallskip

\par}

\section{Introduction}

Let $I\subseteq [0,\infty)$ be connected. A curve $\gamma:M \times I \rightarrow \R^2$, where $M$ is either $\S^1$ or $\R$, evolves by the curve shortening flow if it satisfies the equation
\begin{equation}
         \begin{split}\label{csf-eq1}
             \frac{d\gamma}{dt} \cdot \nu &= {\kappa},
         \end{split}
\end{equation}
where $\nu$ is a unit normal to $\gamma(\cdot,t)$ and $\kappa$ the geodesic curvature so that $\kappa\nu=\vec{\kappa}$ is the geodesic curvature vector. The question we are considering is whether given some initial data $\gamma_0$, does there always exist a solution starting from it and if so, is it unique? Since a reparameterization of a solution is also a solution, when talking about uniqueness of the solution, it is understood geometrically. This means that two solutions are identified if the images agree at every time. One important corollary of the main result will be the following.

\begin{theorem}\label{uniqueness-theorem}
    Let $\gamma_0:\R\rightarrow\R^2$ be locally-Lipschitz proper embedded curve and further let $\gamma^1,\gamma^2:\R \times [0,T]\rightarrow\R^2$ be  uniformly-proper embedded solutions to \eqref{csf-eq1}  with $\gamma^1(\cdot,0)=\gamma^2(\cdot,0)$. Then $\gamma^1(\R,t)=\gamma^2(\R,t)$ for all $t\in[0,T]$.
\end{theorem}

The second important corollary gives the maximal existence time in the only case still open as will be explained in the introduction. This thus fully resolves the existence and uniqueness problem of non-compact uniformly-proper embedded solutions.

\begin{theorem}\label{max-time-ex-thm}
    Let $\gamma_0:\R\rightarrow\R^2$ be locally-Lipschitz  proper embedded curve with $A_0=A(\gamma_0)<\infty$. There exists a uniformly-proper embedded solution $\gamma:\R\times[0,A_0/\pi)\rightarrow \R^2$ to \eqref{csf-eq1} with $\gamma_0=\gamma(\cdot,0)$. Here $A_0/\pi$ is the maximal such time. 
\end{theorem}
\noindent Here, by the maximal time, we mean that the flow cannot be extended past this point. By locally-Lipschitz curve we mean it is locally a graph of a Lipschitz function.

In the classical setting, when the initial curve $\gamma_0$ is a smooth closed embedded loop, the existence and uniqueness of the flow has been fully solved by Gage--Hamilton \cite{gage1986heat} and Grayson \cite{grayson1987heat}. In particular, if $A_0$ is the area of the domain enclosed by $\gamma_0$, then the flow is shown to always exist up to time $T={A_0}/{(2\pi)}$, before it shrinks to a point like a circle. The constant ${A_0}/{(2\pi)}$ appears from the fact that the area of the domain enclosed by $\gamma(\cdot,t)$ equals
\begin{equation}\label{area-formula-compact}
    A(t) = A_0-2\pi t.
\end{equation}
This fact is easily derived in the compact setting. Following Green's formula we have
\begin{equation}\label{area-derivation-formula}
    A'(t) = -\int_{\gamma(\S^1,t)}\kappa \d s  = -2\pi
\end{equation}
which gives the formula after integration.
In the case when $\gamma_0$ is a smooth non-compact proper embedded initial curve we need to be a bit careful. It was shown by Peachey \cite{peachey2022geometric} that in general, complete non-compact solutions to \eqref{csf-eq1} need not be unique nor even satisfy the avoidance principle with compact solutions without extra assumption on properness. A solution $\gamma:\R \times I \rightarrow \R^2$ to \eqref{csf-eq1} is called \textit{uniformly-proper} if $\gamma$ is proper as a map from $\R\times K$ for each compact $K\subseteq I$.

The existence and uniqueness of uniformly-proper solutions, starting from a smooth non-compact proper embedded initial curve $\gamma_0$, has been partially solved by Chou and Zhu \cite{chou1998shortening}. They managed to show the existence for all times in the case when $\gamma_0$ splits the plane into two components of infinite area. Moreover, in the case when $\gamma_0$ is $C^{4,\alpha}$, has asymptotically flat ends, has finite total absolute curvature and it splits the plane into two components, one of which has finite area, they manage to prove the existence for maximal time $T={A_0}/{\pi}$, where the constant comes from the computation of the area formula
\begin{equation}\label{area-formula-non-compact}
    A(t)=A_0-\pi t
\end{equation}
which is similarly derived from \eqref{area-derivation-formula}, where the second equality comes to $-\pi$ instead, since the tangents of the asymptotic ends form an angle of $\pi$ in the limit. We show in \cite[Theorem 1.1]{bajuk} that their argument may be adapted to show the existence of a solution out of any $\gamma_0$ which splits the plane into two components, one of which has finite area, yet only for time up to $T={A_0}/{(2\pi)}$. The bottleneck in getting the expected maximal existence time was not being able to derive \eqref{area-formula-non-compact} in such a general setting.

Regarding uniqueness, before this, the best known uniqueness result comes from Chou and Zhu \cite{chou1998shortening} where they manage to get uniqueness in the case when $\gamma_0$ has graphical ends. In \cite[Proposition 1.5]{bajuk} we show that given two smooth non-compact proper embedded initial curves $\gamma^1_0$, $\gamma^2_0$ that are mutually non-intersecting and together enclose a domain with finite area, then there exist uniformly-proper solutions $\gamma^1$ and $\gamma^2$ coming out of $\gamma_0^1$ and $\gamma_0^2$ respectively that stay mutually disjoint throughout their common interval of existence and the area of the enclosed domain is non-increasing in time. There we remark \cite[Remark 1.6]{bajuk} that a more general result regarding area conservation would be enough to prove uniqueness of uniformly-proper non-compact embedded solutions.

This is all to say that area theorems are of big help when proving both maximal-time existence and uniqueness theorems. In this article we prove the general area conservation theorem which then with previous work in \cite{bajuk} allows us to answer the remaining maximal-time existence and uniqueness theorems, that is in the finite area case we get maximal time $T=A_0/\pi$ and show that all uniformly-proper solutions are unique.

\begin{figure}[htbp]\label{fig-finite-area}
    \centering
    \includegraphics[width=0.75\textwidth]{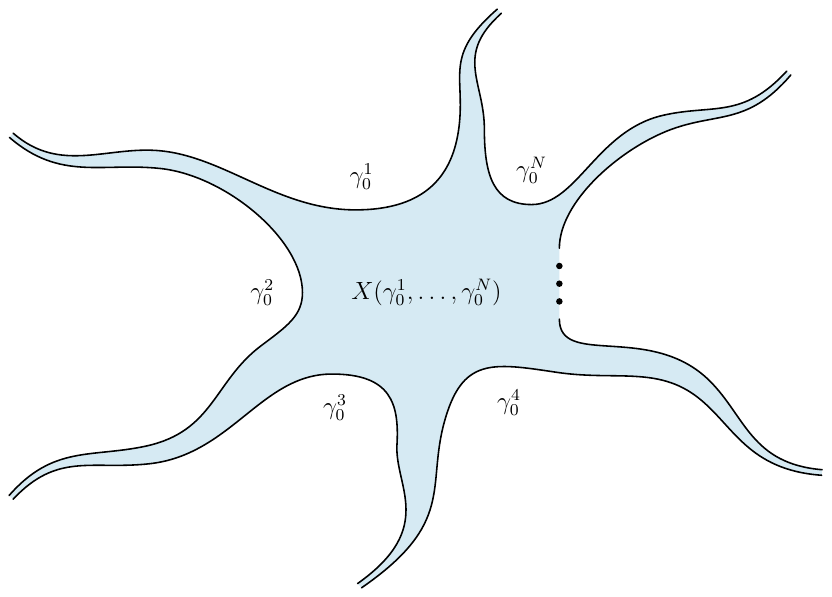}
    \caption{Sketch of a finite region enclosed by $N$ embedded initial curves.}
\end{figure}

A consequence of the Jordan curve theorem tells us that $N$ continuous proper embedded planar curves $\gamma_i:\R\rightarrow\R^2$, $i=1,\ldots,N$, that are pairwise non-intersecting split the plane into $N+1$ regions. In the case $N\ge2$, denote by $X(\gamma_{1},\ldots,\gamma_{N})$, if it exists, the unique connected component of $\R^2\backslash (\gamma_{1}(\R) \cup \cdots \cup \gamma_{N}(\R))$ with
\[
\partial X(\gamma_{1},\ldots,\gamma_{N}) = \gamma_{1}(\R) \cup \cdots \cup \gamma_{N}(\R).
\]
If $N=1$, let $X(\gamma_1)$ denote denote the connected component of $\R^2\backslash\gamma_1(\R)$ with finite area, otherwise choose either. Further we denote
\[
A(\gamma_{1},\ldots,\gamma_{N}) = \text{Area}(X(\gamma_{1},\ldots,\gamma_{N})),
\]
where here and in the rest of the text $\text{Area}=\mathcal{L}^2$ is the 2-dimensional Lebesgue measure on $\R^2$. In the article, the standard assumption will be that the $N$ curves are evolving by the uniformly-proper curve shortening flow that keeps the curves pairwise non-intersecting. In this case $X(\gamma_1(\cdot,t), \ldots ,\gamma_N(\cdot,t))$ will exist for all $t$ where the flow is defined, if it exists at $t=0$. In the case $N=1$, we choose an orientation for $\gamma_1$ and then with $X(\gamma_1(\cdot,t))$ denote the component on the same side of the curve for all $t$ where the flow is defined. The sketch of the setup can be seen in Figure~\ref{fig-finite-area}

The main result is the following.

\begin{theorem}\label{ar-con-th}
    Take $N\in\N$. Let $\gamma^i:\R \times [0,T]\rightarrow\R^2$ for $i = 1,\ldots,N$ be  uniformly-proper embedded solutions to \eqref{csf-eq1} with $\gamma_0^i = \gamma^i(\cdot,0)$ locally-Lipschitz for $i=1,\ldots,N$ such that $\gamma^i(\cdot,t)$ are pairwise non-intersecting for all $t\in[0,T]$. Further assume that $X(\gamma_0^1, \ldots ,\gamma_0^N)$ exists and that $A_0 = A(\gamma_0^1, \ldots ,\gamma_0^N) < \infty$. Then
    \[
        A(\gamma^1(\cdot,t),\ldots,\gamma^N(\cdot,t)) = A_0 + (N-2)\pi t
    \]
    for every $t\in[0,T]$.
\end{theorem}

All except for the last section will be concerned with the proof of this theorem. As mentioned earlier, the theorem gives us uniqueness of non-compact uniformly-proper flows and in the case when $A(\gamma_0)<\infty$ for the initial curve $\gamma_0$ also maximal-time existence. Uniqueness now allows us to prove the avoidance principle of uniformly-proper curves.

\begin{theorem}\label{avoidance-principle}
    Let $\gamma^1,\gamma^2:\R \times [0,T]\rightarrow\R^2$ be  uniformly-proper embedded solutions to \eqref{csf-eq1} where $\gamma_0^i = \gamma^i(\cdot,0)$ are locally-Lipschitz for $i=1,2$. If $\gamma^1_0$ and $\gamma^2_0$ are mutually non-intersecting, then so are $\gamma^1(\cdot,t)$ and $\gamma^2(\cdot,t)$ for all $t\in[0,T]$.
 \end{theorem}

 This now also strengthens the main theorem.

\begin{theorem}\label{improved-area-conservation-th}
    Take $N\in\N$. Let $\gamma_0^i:\R\rightarrow\R^2$ for $i = 1,\ldots,N$ be embedded locally-Lipschitz proper curves that are pairwise non-intersecting. Let $\gamma^i:\R \times [0,T]\rightarrow\R^2$ for $i = 1,\ldots,N$ be  uniformly-proper embedded solutions to \eqref{csf-eq1} with $\gamma_0^i = \gamma^i(\cdot,0)$. If $X(\gamma_0^1, \ldots ,\gamma_0^N)$ exists and $A_0 = A(\gamma_0^1, \ldots ,\gamma_0^N) < \infty$, then
    \[
        A(\gamma^1(\cdot,t),\ldots,\gamma^N(\cdot,t)) = A_0 + (N-2)\pi t
    \]
    for every $t\in[0,T]$.
\end{theorem}

\subsection{Proof idea and organization of the paper}

We present the idea of the main proof by proving a simpler case of the full theorem with only one curve with ends being graphical over the same line.
\begin{proposition}
    Let $\gamma:\R \times [0,T]\rightarrow\R^2$ be a uniformly-proper embedded solution with graphical ends over the same line. Further assume $A_* = \sup_{t\in[0,T]} A(\gamma(\cdot,t))<\infty$. Then
    \[
        A(\gamma(\cdot,t)) = A(\gamma_0) - \pi t
    \] 
    for every $t\in[0,T]$.
\end{proposition}
\begin{proof}
    \textit{Step 1: Coordinates over the ends.}
    Let $\gamma$ have graphical ends over line $\ell$. There exist functions $u_0,u_1:[0,\infty)\times[0,T]\rightarrow\R$, $u_0<u_1$, such that the ends of $\gamma(\cdot,t)$ can be represented as graphs of $u_0$ and $u_1$ over $\ell$. Without loss of generality assume that $\ell$ is the $x$-axis.
    \\[10pt]
    \textit{Step 2: Equation in the coordinates}. The functions $u_0$ and $u_1$ must satisfy the graphical curve shortening flow equation 
    \[
    u_t = \partial_x \arctan(u_x)
    \]
    over $[0,\infty)\times[0,T]$.
    \\[10pt]
    \textit{Step 3: Potential and its equation.} We define $W:[0,\infty)\times[0,T]\rightarrow\R$
    \[
    W(x,t) = \int_0^x (u_1(x',t)-u_0(x',t)) \d x' + \int_0^t (\arctan((u_1)_x(0,t')) - \arctan((u_0)_x(0,t'))) \d t'.
    \]
    Then
    \begin{align*}
        W_t(x,t) &= \int_0^x ((u_1)_t(x',t)-(u_0)_t(x',t)) \d x'+ \arctan((u_1)_x(0,t)) - \arctan((u_0)_x(0,t)) \\
        &= \arctan((u_1)_x(x,t)) - \arctan((u_0)_x(x,t)) \\
        &= B(x,t) W_{xx}(x,t)
    \end{align*}
    where
    \[
    B(x,t) = \frac{\arctan((u_1)_x(x,t)) - \arctan((u_0)_x(x,t))}{(u_1)_x(x,t)-(u_0)_x(x,t)}
    \]
    is smooth, positive and bounded above by $1$.
    \\[10pt]
    \textit{Step 4: Equation analysis.} We have
    \[
    |W| \le A_* + \pi T < \infty.
    \]
    Set $L_0 = \int_0^\infty (u_1(x,0)-u_0(x,0))\d x < \infty$.
    \\[10pt]
    \textit{Claim:} $\lim_{x\rightarrow\infty} W(x,t)= L_0$ for every $t\in[0,T]$
    \begin{proof}[Proof of claim]
        Let $\varepsilon>0$. As $\lim_{x\rightarrow\infty} W(x,0)= L_0$ there exists $R\ge 0$ such that $$0\le L_0-W(x,0) \le\varepsilon$$ for every $x\ge R$. Set $M=\sup_{(x,t)\in [0,\infty)\times [0,T]}|W(x,t)-L_0|<\infty$. We define a barrier
        \[
        \phi(x,t) = \varepsilon + Me^{t-(x-R)}.
        \]
        Then
        \[
        (\partial_t-B\partial_{xx})\phi = (1-B)Me^{t-(x-R)} \ge 0
        \]
        $|W(\cdot,0)-L_0|- \phi(\cdot,0)\le0$ on $[R,\infty)$ and  $|W(R,\cdot)-L_0|-\phi(R,\cdot)\le0$ on $[0,T]$. Thus we may apply Lemma~\ref{appendix-simple-max-pr} to $\pm (W-L_0)- \phi$ to get
        \[
        |W(x,t)-L_0|\le \varepsilon + Me^{t-(x-R)}
        \]
        for $(x,t)\in [R,\infty)\times [0,T]$. Letting $x\rightarrow\infty$ we get
        \[
        \limsup_{x\rightarrow\infty}|W(x,t)-L_0|\le \varepsilon.
        \]
        Letting $\varepsilon\rightarrow0$ proves the claim.
        \end{proof}    
    \noindent\textit{Step 5: Area calculation.}
    For $q\ge0$ denote $A_t(q)=\text{Area}(X(\gamma(\cdot,t))\cap \{x\le q\})$. By Green's formula
    \[
    \partial_tA_t(q) = -\pi/2 - \arctan((u_0)_x(q,t)) -\pi/2 + \arctan((u_1)_x(q,t)) = -\pi + W_t(q,t).
    \]
    Thus $A_q(t) = A_q(0) + W(q,t) - W(q,0) -\pi t$. Using the claim, letting $q\rightarrow\infty$ proves the proposition.
    
\end{proof}

All the remaining sections except the last one are devoted to proving Theorem~\ref{ar-con-th}. The proof will share some similarities with the presented simpler case. The organization of the paper and the proof is the following
\begin{itemize}
    \item Section 2: Similarly as in Step 1, this section is devoted to obtaining the right coordinates which we get by foliating the plane.
    \item Section 3: Similarly as in Step 2, in this section we derive the equation the functions need to satisfy in these new coordinates.
    \item Section 4: This step is missing in the simpler case. We prove existence of interpolation solutions.
    \item Section 5: Similarly as in Step 3, Step 4 and Step 5, we define the potential in these new coordinates, do analysis on the equation we get from the potentials and then finish the proof.
    \item Section 6: We prove the remaining theorems which are quick corollaries of Theorem~\ref{ar-con-th}.
\end{itemize}

\section{Foliation and evolving coordinates}

In this section we will foliate the plane outside of a compact set in a particular way. This will give us the coordinates in which we will work in all remaining sections.

\begin{proposition}\label{fol-prop}
    Let $\gamma^i:\R \times [0,T]\rightarrow\R^2$ for $i = 1,\ldots,N$ be smooth and satisfy the assumptions of Theorem~\ref{ar-con-th}. For some $q_0 > 2\pi T$ there exists a family of compact curve shortening flows $(\Sigma_q(t))_{q\ge q_0}$ in $\R^2$ for $t\in [0,T]$, with $\Sigma_q(t) = \partial D_q(t)$ where $D_q(t)$ is an open disk such that
    \begin{itemize}
        \item $(\Sigma_q(t))_{q\ge q_0}$ is a foliation of $\R^2\backslash {D}_{q_0}(t)$,
        \item $\textup{Area}(D_q(0))=q$ and thus $\textup{Area}(D_q(t)) = q-2\pi t$ for all $(q,t)\in [q_0,\infty)\times[0,T]$,
        \item $\Sigma_q(t)$ intersects the curves $\gamma^i(\R,t)$ exactly twice and transversely for all $i=1,\ldots,N$ and $(q,t)\in [q_0,\infty)\times[0,T]$,
        \item $\rho(q)=\min_{t\in[0,T]}\min_{x\in\Sigma_q(t)}|x| \rightarrow \infty$ as $q \rightarrow \infty$.
    \end{itemize}
     More precisely, there exists a smooth map $Z:[q_0, \infty)\times\S^1\times[0,T]\rightarrow\R^2$ such that
    \begin{itemize}
        \item $Z([q_0,\infty),\S^1,t)=\R^2\backslash {D_{q_0}(t)}$ and $Z(\cdot,\cdot,t)$ is a diffeomorphism onto its image for every $t\in[0,T]$,
        \item $Z(q,\S^1,t)=\Sigma_q(t)$ for all $(q,t)\in [q_0,\infty)\times[0,T]$.
    \end{itemize}
    
\end{proposition}

\begin{proof}
    Let $Z_0:[q_0, \infty)\times\S^1\rightarrow\R^2$ be the foliation from Lemma~\ref{appendix-foliation} and if needed increase $q_0$ so that $q_0>2\pi T$. Following \cite[§4]{chou1998shortening}, we define the map $Z:[q_0, \infty)\times\S^1\times[0,T]\rightarrow\R^2$ as $Z(q,w,t)=Z_0(q,w)(t)$ where we flow each curve $Z_0(q,\cdot)$ by the curve shortening flow, to get a time dependent foliation that exists for each $t\in[0,T]$ and set $Z(q,\S^1,t)=\Sigma_q(t)$. The area formula is clear from the properties of the curve shortening flow.
    
    Take $R>0$ big enough so that $B_R$ contains $\gamma^i(0,t)$ for all $i=1,\ldots,N$ and $t\in[0,T]$. If needed increase $q_0$ so that $\Sigma_q(0)$ encloses $\partial B_{\sqrt{R^2+2T+1}}$ for every $q>q_0$. Then by the avoidance principle $\Sigma_q(t)$ encloses $\partial B_R$ for every $(q,t)\in [q_0,\infty)\times[0,T]$. Thus every $\Sigma_q(t)$ intersects each $\gamma^i(\R,t)$ at least twice and as at time $t=0$, each $\Sigma_q(0)$ intersects each $\gamma^i(\R,0)$ exactly twice, by the intersection principle \cite[Theorem~2.4.10]{sobnack2024geometric} the number of intersections must be exactly two for all $t\in[0,T]$.

    To see that $\rho(q)\rightarrow\infty$ note again that by the avoidance principle if $\Sigma_q(0)$ encloses $\partial B_{\sqrt{R^2+2T+1}}$ then $\Sigma_q(t)$ encloses $\partial B_R$ for every $t\in[0,T]$.
\end{proof}

\begin{remark}
    It was key here that $\gamma^i$ are uniformly proper to be able to use the intersection principle with the foliation. This is the only place in the text where this assumption is directly needed.
\end{remark}

From now, fix some smooth $\gamma^i:\R \times [0,T]\rightarrow\R^2$ for $i = 1,\ldots,N$ satisfying the assumptions of Theorem~\ref{ar-con-th} and fix some foliation $(\Sigma_q(\cdot))_{q\ge q_0}$ for some $q_0$ with $\Sigma_q(t) = \partial D_q(t)$ where $D_q(t)$ is a disk and $Z$ from Proposition \ref{fol-prop}. For $t\in[0,T]$ denote $\E_t = \R^2\backslash {D}_{q_0}(t)$, that is the foliated exterior at time $t$. We orient each $\Sigma_q(t)$ counterclockwise.

Let $x\in\E_t$. Suppose $x \in\Sigma_q(t)$. We define $\psi(x,t)$ locally, to be the angle of the oriented unit tangent of $\Sigma_q(t)$ at $x$. We can see it is smooth as $Z$ is smooth. We can extend its gradient to a global function $$\nabla_x\psi:\bigcup_{t\in[0,T]}\E_t\times\{t\}\rightarrow\R^2.$$ Lastly define $J:\R^2\rightarrow\R^2$ as $J(x,y)=(-y,x)$.

\begin{proposition}\label{coor-prop}
    There exist smooth time-dependent coordinates 
    \[
    \X:[q_0,\infty)\times \S^1\times[0,T] \rightarrow \R^2
    \]
    such that $\X(\cdot,\cdot,t)$ is a diffeomorphism onto $\E_t$,  $\X(q,\S^1,t)=\Sigma_q(t)$ for every $(q,t)\in[q_0,\infty)\times [0,T]$ and
    \begin{equation}\label{coor-time-der}
        \X_t(q,v,t) = J\nabla_x\psi(\X(q,v,t),t)
    \end{equation}
    and
    \begin{equation}\label{coor-det}
        \det(\X_q(q,v,t),\X_v(q,v,t)) = 1
    \end{equation}
    for all $(q,v,t)\in[q_0,\infty)\times \S^1\times[0,T]$.
\end{proposition}

\begin{proof}
        Take $\S^1=\R/\Z$ and denote by $\tilde{Z}:[q_0,\infty)\times \R\times[0,T] \rightarrow \R^2$ the lift of $Z$. By the orientation we have $j = \det(\tilde{Z}_q,\tilde{Z}_v)>0$. For $q_2 > q_1 \ge q_0$ we have
        \[
        q_2-q_1 = \text{Area}(D_{q_2}(0)\backslash D_{q_1}(0)) = \int_{q_1}^{q_2}\int_0^1 \det(\tilde{Z}_q(q,v,0),\tilde{Z}_w(q,v,0))\d v\d q.
        \]
        Thus $\int_0^1 \det(\tilde{Z}_q(q,v,0),\tilde{Z}_v(q,v,0))\d v=1$ for all $q\ge q_0$. Define $$w(q,v) = \int_0^v \det(\tilde{Z}_q(q,v',0),\tilde{Z}_v(q,v',0))\d v'$$
        and define $v(q,w)$ so that $v(q,\cdot)$ is the inverse of $w(q,\cdot)$.
        
        Set $\tilde{\X}_0(q,w)=\tilde{Z}(q,v(q,w),0)$. Then
        \begin{equation}\label{det-coord-comp}
             \det((\tilde{\X}_0)_q(q,w),(\tilde{\X}_0)_w(q,w)) = \det(\tilde{Z}_q+v_q\tilde{Z}_v,v_w\tilde{Z}_v) = 
           \frac{1}{w_v}\det(\tilde{Z}_q,\tilde{Z}_v)= 1. 
        \end{equation}
        Since $w(q,v+1) = w(q,v)+1$, this induces a map $\X_0:[q_0,\infty)\times \S\rightarrow\R^2$, $\X_0(q,w)=Z(q,v(q,w),0)$. 

        Denote $V=J\nabla_x\psi$. Then at $x\in\Sigma_q(t)$ we have
        \[
        V\cdot\nu_{\Sigma_q(t)}=\nabla_x\psi(x,t)\cdot \tau_{\Sigma_q(t)} = \partial_{s_{\Sigma_q(t)}} \psi(x,t) = \kappa_{\Sigma_q(t)},
        \]
        where $\nu_{\Sigma_q(t)}$, $\tau_{\Sigma_q(t)}$, $\partial_{s_{\Sigma_q(t)}}$ and $\kappa_{\Sigma_q(t)}$ are the normal vector, tangent vector, arc-length derivative and the curvature of $\Sigma_q(t)$ at $(x,t)$. Thus as $\Sigma_q(t)$ evolves by the curve shortening flow, the vector field $(V,1)$ must be tangential to the space time surface
        \[
        \{ (x,t) \in \R^2\times[0,T] \ | \ x\in\Sigma_q(t), \ t\in[0,T] \}.
        \]
        Thus the flow of $(V,1)$ exists on $[0,T]$ and maps $\Sigma_q(0)$ diffeomorphically to $\Sigma_q(t)$ for all $t\in[0,T]$. Thus there exists a unique solution
        \[
        \X:[q_0,\infty)\times \S^1\times[0,T] \rightarrow \R^2
        \]
        to $\X_t(q,v,t) = J\nabla_x\psi(\X(q,v,t),t)$ and $\X(\cdot,\cdot,0)=\X_0$ and satisfies $\X(q,\S^1,q)=\Sigma_q(t)$.

        Lastly, it is easy to see that $\text{div}(V)=0$. Thus
        \[
        \partial_t \det(\X_q,\X_w) = \text{div}(\X_t)\det(\X_q,\X_w) = 0.
        \]
        Hence the proposition follows from \eqref{det-coord-comp}.
         
\end{proof}

From now fix some time-dependent coordinates $\X$ from Proposition~\ref{coor-prop} and further denote by $\tilde{\X}:[q_0,\infty)\times \R\times[0,T] \rightarrow \R^2$ the lift of $\X$.

Now suppose $[a,b] \subseteq [q_0,\infty)$ and that $u_0,u_1:[a,b]\times[0,T]\rightarrow\R$ are smooth functions such that $0<u_1-u_0<1$. Then for a fixed $t\in[0,T]$ 
\[
q\mapsto\tilde{\X}(q,u_0(q,t),t) \ \text{ and } \ q\mapsto\tilde{\X}(q,u_1(q,t),t)
\]
are smooth embedded non-intersecting curves inside $\overline{D}_b(t)\backslash D_a(t)$ with $\tilde{\X}(a,u_i(a,t),t)\in \Sigma_a(t)$ and $\tilde{\X}(b,u_i(b,t),t)\in \Sigma_b(t)$ for $i=0,1$. One advantage of the new coordinates is the following.

\begin{proposition}\label{integral-to-area}
    Let $[a,b] \subseteq [q_0,\infty)$ and let $u_0,u_1:[a,b]\times[0,T]\rightarrow\R$ be smooth such that $0<u_1-u_0<1$. For every $t\in[0,T]$ we have
    \[
    \int_a^b \left(u_1(q,t)-u_0(q,t)\right)\d q = \textup{Area}(\{\tilde{\X}(q,v,t)\in\R^2\ | \ a\le q \le b, \ u_0(q,t) \le v \le u_1(q,t) \}),
    \]
    that is, the integral of the difference is the area of the strip between the curves $\tilde{\X}(a,u_0,t)$ and $\tilde{\X}(a,u_1,t)$.
\end{proposition}
\begin{proof}
    The lift $\tilde{\X}(\cdot,\cdot,t)$ bijectively maps the set
    \[
    \{(q,v)\in\R^2\ | \ q\in[a,b], v\in[u^\sigma_0(q,t),u^\sigma_1(q,t)] \}
    \]
    onto
    \[
    \{\tilde{\X}(q,v,t)\in\R^2\ | \ a\le q \le b, \ u_0(q,t) \le v \le u_1(q,t) \}.
    \]
    Thus the proposition follows from \eqref{coor-det}.
\end{proof}

The new coordinates also immediately give us a finite upper bound. 

\begin{proposition}\label{finite-area-estimate}
    Let $\gamma^i:\R \times [0,T]\rightarrow\R^2$ for $i = 1,\ldots,N$ be smooth and satisfy the assumptions of Theorem \ref{ar-con-th}. Then
    \[
        A(\gamma^1(\cdot,t),\ldots,\gamma^N(\cdot,t)) \le A_0 + (2N-2)\pi t.
    \]

\end{proposition}

\begin{proof}
    Set $X(q,t) = X(\gamma^1(\cdot,t), \ldots ,\gamma^N(\cdot,t))\cap D_q(t)$  and $A_t(q) = \text{Area}(X(q,t))$ for all $q\ge q_0$. As $\Sigma_q(t)$ intersects each $\gamma^i(\R,t)$ exactly twice and transversely, the boundary $\partial X(q,t)$ must be composed of $2N$ smooth edges, with angles $\alpha_i\in(0,\pi)$, $i=1,\ldots,2N$, in between. By Green's formula
    \[
    \partial_tA_t(q) = -\sum_e\int_e\kappa \d s
    \]
    where we sum over the $2N$ edges. By the turning theorem
    \[
    \sum_e\int_e\kappa \d s + \sum_{i=1}^{2N}(\pi-\alpha_i) = 2\pi.
    \]
    Hence
    \[
    \partial_tA_t(q) = (2N-2)\pi - \sum_{i=1}^{2N}\alpha_i\le(2N-2)\pi.
    \]
    Integrating in $t$ gives us $A_t(q)\le A_0 + (2N-2)\pi t$ for all $q\ge q_0$. Letting $q\rightarrow\infty$ proves the proposition.
\end{proof}

\section{Curve shortening flow in new coordinates}\label{section-new-pde}

\begin{figure}[htbp]\label{fig-strips}
    \centering
    \includegraphics[width=0.75\textwidth]{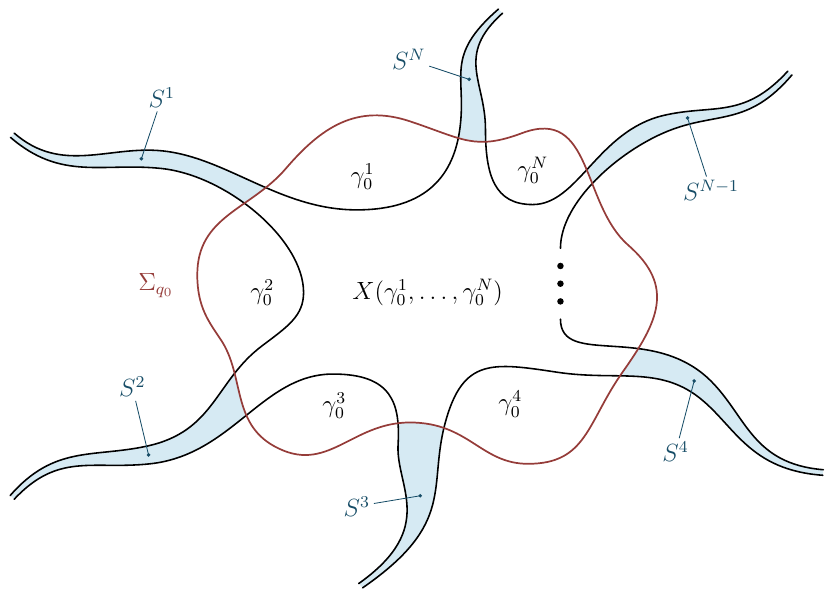}
    \caption{Sketch of the $N$ strips $S^\sigma$.}
\end{figure}

The set $X(\gamma^1(\cdot,t), \ldots ,\gamma^N(\cdot,t))\backslash {D}_{q_0}(t)$ has $N$ connected components for all $t\in[0,T]$ which we denote by $S^\sigma(t)$, $\sigma=1,\ldots,N$. We have
\[
\partial S^\sigma(t) \subseteq \Sigma_{q_0}(t)\cup\gamma^{\sigma_0}(\R,t)\cup\gamma^{\sigma_1}(\R,t)
\]
for some indices $\sigma_0,\sigma_1\in\{1,\ldots,N\}$. Sketch of this can be seen in Figure~\ref{fig-strips}. For every $\sigma\in\{1,\ldots,N\}$, after swapping $\sigma_0$ and $\sigma_1$ if needed, there exist functions $u_0^\sigma,u_1^\sigma:[q_0,\infty)\times[0,T]\rightarrow\R$ such that
\[
\{\tilde{\X}(q,u^\sigma_i(q,t),t)\in\R^2 \ | \ q\in[q_0,\infty) \} \subseteq \partial S^\sigma(t)\cap \gamma^{\sigma_i}(\R,t)
\]
for $i=0,1$ for all $t\in[0,T]$ and $0 < u^\sigma_1-u^\sigma_0 <1$. In other words, functions $u_0^\sigma$ and $u_1^\sigma$ represent the boundary of the $\sigma$-th end of  $X(\gamma^1(\cdot,t), \ldots ,\gamma^N(\cdot,t))$ in the coordinates dictated by the foliation $(\Sigma_q(t))_{q\ge q_0}$.

The curves $\gamma^j$ evolve by the curve shortening flow. The goal of this section is to derive the corresponding equation for functions $u^\sigma_i$. For this we define the function
\[
f:(q_0,\infty)\times\R\times\R\times[0,T]\rightarrow(0,\pi)
\]
as
\[
f(q,v,p,t) = \arctan\left(\tilde{\X}_v(q,v,t)\cdot\left(\tilde{\X}_q(q,v,t)+p\tilde{\X}_v(q,v,t)\right)\right) + \frac{\pi}{2}.
\]
By \eqref{coor-det} it can be seen that $\det(-\tilde{\X}_v,\tilde{\X}_q+p\tilde{\X}_v) = 1$ and thus the image of $f$ is indeed contained in $(0,\pi)$. Moreover, note the following. Denote by $\vartheta$ the counterclockwise angle between the vectors
\[
-\tilde{\X}_v(q,v,t) \ \text{ and } \ \tilde{\X}_q(q,v,t)+p\tilde{\X}_v(q,v,t).
\]
As above by $\det(-\tilde{\X}_v,\tilde{\X}_q+p\tilde{\X}_v) = 1$ we have $\vartheta\in(0,\pi)$. Moreover
\[
\cot \vartheta=\frac{(-\tilde{\X}_v)\cdot (\tilde{\X}_q+p\tilde{\X}_v)}{\det(-\tilde{\X}_v,\tilde{\X}_q+p\tilde{\X}_v)}=(-\tilde{\X}_v)\cdot (\tilde{\X}_q+p\tilde{\X}_v).
\]
Thus in fact
\[
f = \arctan(\tilde{\X}_v\cdot (\tilde{\X}_q+p\tilde{\X}_v))+\frac{\pi}{2}=\text{arccot}((-\tilde{\X}_v)\cdot (\tilde{\X}_q+p\tilde{\X}_v)) = \vartheta.
\]
Thus $f(q,v,p,t)$ can also be defined as the counterclockwise angle between $-\tilde{\X}_v(q,v,t)$ and $\tilde{\X}_q(q,v,t)+p\tilde{\X}_v(q,v,t)$. This will prove useful in the proof of the proposition.

\begin{proposition}
    Let $u:I \times [0,T]\rightarrow\R$ be a smooth function for some interval $I\subseteq[q_0,\infty)$. Then $Y:I\times[0,T]\rightarrow\R^2$ defined as $Y(q,t)=\tilde{\X}(q,u(q,t),t)$ evolves by the curve shortening flow if and only if
    \begin{equation}\label{fol-pde}
        u_t = \partial_q f(q,u,u_q,t) = a(q,u,u_q,t)u_{qq}+b(q,u,u_q,t),
    \end{equation}
    where $a(q,v,p,t)=f_p(q,v,p,t)$ and $b(q,v,p,t)=f_q(q,v,p,t)+pf_v(q,v,p,t)$. In particular $u_i^\sigma$ solve \eqref{fol-pde} for all $i=0,1$, $\sigma=1,\ldots,N$.
\end{proposition}

\begin{proof}
    Let $\tau = Y_q/|Y_q|$ be the tangent, $\nu = J\tau$ be the unit normal and $\kappa = |Y_q|^{-1}\theta_q$ be the curvature where $\theta$ is the local angle of the tangent. We have 
    \[
    Y_t\cdot \nu = -\det(Y_t,\tau) = \frac{\det(Y_q,Y_t)}{|Y_q|} 
    \]
    where we used the identity
    \begin{equation}\label{det-dot-identity}
        \det(u,v)=-u\cdot Jv
    \end{equation}
    for $u,v\in\R^2$. Thus $Y$ solves the curve shortening flow if and only if $\det(Y_q,Y_t) = \theta_q$. On the other hand
    \begin{align*}
        \det(Y_q,Y_t) &= \det(\tilde{\X}_q+u_q\tilde{\X}_v,\tilde{\X}_t+u_t\tilde{\X}_v) \\
        &=u_t\det(\tilde{\X}_q,\tilde{\X}_v) + \det(\tilde{\X}_q+u_q\tilde{\X}_v,\tilde{\X}_t) \\
        &=u_t + \det(Y_q,J\nabla_x\psi(Y,t)) \\
        &=u_t + Y_q \cdot \nabla_x\psi(Y,t) \\
        &=u_t +\partial_q \psi(Y(q,t),t)
    \end{align*}
    where we used \eqref{coor-det}, \eqref{coor-time-der} and \eqref{det-dot-identity}. Thus $Y$ solves the curve shortening flow if and only if
    \[
    u_t = \partial_q (\theta-\psi(Y,t)).
    \]
    Thus the proposition follows by noting that $\theta(q,t)-\psi(Y(q,t),t) + \pi$ is exactly the angle between $Y_q = \tilde{\X}_q+u_q\tilde{\X}_v$ and $-\tilde{\X}_v$, that is
    \[
    f(q,u(q,t),u_q(q,t),t) = \theta(q,t)-\psi(Y(q,t),t)+\pi  \quad  (\text{mod }2\pi).
    \]
\end{proof}

\begin{remark}
    In the proof we saw that $f(q,u(q,t),u_q(q,t),t)$ is the angle between $-\tilde{\X}_v(q,u(q,t),t)$ and $Y_q(q,t)$. Note that a curve $\gamma$ solves the curve shortening flow if $\gamma_t\cdot\nu=\partial_s \theta$ where $\theta$ is the local angle of the tangent of $\gamma$. This corresponds to our equation $u_t=\partial_q f(q,u,u_q,t)$ where we need to measure the change of angle with respect to $\tilde{\X}_v$ to account for the fact that our coordinates are also moving in time.
\end{remark}

\begin{remark}
    Suppose for a moment that we have a foliation of $\R^2$ with non-compact leaves $\Sigma_q(t)=\{q\}\times\R$. In this case $f(q,u,u_q,t) = \arctan(u_q)+\frac{\pi}{2}$. Therefore the equation \eqref{fol-pde} recovers the graphical curve shortening flow
    \[
    u_t = \partial_q\arctan(u_q).
    \]
\end{remark}

\begin{lemma}\label{coef-bounds}
    Let $a(q,v,p,t)$ and $b(q,v,p,t)$ be the same as in \eqref{fol-pde} and let $I\Subset (q_0,\infty)$ be a compact interval. There exist constants $c=c(I,T,\X)>0$ and $C=C(I,T,\X)>0$ such that for every $(q,v,p,t)\in I\times\R\times\R\times[0,T]$ we have
    \begin{align*}
        \frac{c}{1+p^2}\le a&\le\frac{C}{1+p^2},
        & |a_q|,|a_v|&\le\frac{C}{1+p^2},
        & |a_p|&\le\frac{C}{(1+|p|)^3},\\
        |b|,|b_q|,|b_v|&\le C,
        & |b_p|&\le\frac{C}{1+p^2}.
    \end{align*}
\end{lemma}
\begin{proof}
    Set $d = \tilde{\X}_v\cdot \tilde{\X}_q$ and $m=\tilde{\X}_v \cdot \tilde{\X}_v$. Then $f=\arctan(d+pm)+\frac{\pi}{2}$ and thus
    \[
    a = \frac{m}{1+(d+pm)^2}, \quad b = \frac{d_q+p(m_q+d_v)+p^2m_v}{1+(d+pm)^2}.
    \]
    Thus the lemma follows by simple algebraic calculations.

\end{proof}

\section{Interpolation solutions}

\begin{theorem}\label{uniform-est}
    Let $[a,b)\subseteq[q_0,\infty)$ where $b\in(a,\infty]$ and let $u_0,u_1:[a,b)\times[0,T]\rightarrow\R$ be smooth, solve \eqref{fol-pde} and satisfy $0<u_1-u_0<1$. Let $a<M<b$. For some $\alpha\in(0,1)$ there exists a $C^{2+\alpha,1+\alpha/2}$ family
    \[
        u_{\lambda,M}:[a,M]\times[0,T]\rightarrow\R
    \]
    of solutions to \eqref{fol-pde} for all $\lambda\in[0,1]$, smooth on $(a,M)\times[0,T]$ such that $u_{0,M}=u_0$, $u_{1,M}=u_1$, $u_{\lambda,M}(\cdot,0)=(1-\lambda)u_0(\cdot,0)+\lambda u_1(\cdot,0)$ and $\partial_\lambda u_{\lambda,M}>0$ where the map
    \[
    [0,1]\rightarrow C^{2+\alpha,1+\alpha/2}([a,M]\times [0,T]), \quad \lambda\mapsto u_{\lambda,M}
    \]
    is $C^1$. All space and time derivatives of $u_{\lambda,M}$ are locally bounded with bounds independent of $\lambda$ and all large enough $M$.
    
    Moreover, for any bounded intervals $I\Subset J \subseteq [q_0,\infty)$ and a classical solution $u:J\times[0,T]\rightarrow\R$ to \eqref{fol-pde} with smooth initial data $u(\cdot,0)$ with $\|u(\cdot,0)\|_{C^i(J)}\le C_i$ for all $i\ge0$, for some constants $C_i>0$, the solution is smooth on $I\times[0,T]$ and for $j,k \in \N_0$ there exists a constant $$C=C(j,k,I,J,T,(C_i)_{i\ge0},\X)$$  such that
    \[
        \|u\|_{C^{j,k}(I\times[0,T])} \le C.
    \]
\end{theorem}

\begin{proof}
    For $a<M<b$ and a solution $u:[a,M]\times[0,T]\rightarrow\R$ to \eqref{fol-pde} set $v=(u-u_0)/(u_1-u_0)$. For $\lambda\in[0,1]$ suppose that $v$ solves the Neumann problem with $v(\cdot,0)=\lambda$ and $v_q(a,\cdot)=v_q(M,\cdot)=0$. Note that $v(\cdot,0)=\lambda$ corresponds to $u(\cdot,0)=(1-\lambda)u_0(\cdot,0)+\lambda u_1(\cdot,0)$ and Robin conditions. Maximum principle applied to $u_1-u$ and $u-u_0$ implies $u_0\le u\le u_1$ and thus $0\le v\le 1$. Similarly we get preservation of initial ordering and uniqueness. In particular now on $\partial[a,M]\times[0,T]$ by the boundary conditions
    \[
    |u_q| = |(1-v)(u_0)_q+v(u_1)_q|\le \max\{|(u_0)_q|,|(u_1)_q|\}. 
    \]
    To get the uniform gradient bound, set $U=u_q$. Then by differentiating \eqref{fol-pde}, $U$ satisfies the equation
    \begin{equation}\label{inter-aux-pde-in-p}
        U_t=a U_{qq} + \partial_q(a)U_q+b_q+b_vU+b_pU_q.
    \end{equation}
    At a, interior spatial maximum of $U(\cdot,t)$ exceeding $\max\{\|(u_0)_q\|_{C([a,M]\times[0,T])},\|(u_1)_q\|_{C([a,M]\times[0,T])}\}$ thus by Lemma~\ref{coef-bounds}
    \[
    U_t\le b_q+b_vU\le C(1+U)
    \]
    for some $C$ depending on $[a,M]$. We can do the same with $-U$. Comparison with a solution of the ODE
    $$\varphi'=C(1+\varphi)$$
    then gives us a uniform bound of $|U|=|u_q|$ on $[a,M]\times[0,T]$. In particular this gives uniform ellipticity. Further for a closed interval $I_r\subseteq[a,M]$ of length $r$ containing $q$ we have
    \begin{align*}
        |u&(q,t)-u(q,s)| \le \\ 
        \le&\left|u(q,t)-\frac1r\int_{I_r}u(q',t)\d q'\right| + \left|\frac1r\int_{I_r}u(q',t)\d q'-\frac1r\int_{I_r}u(q',s)\d q'\right| + \left|u(q,s)-\frac1r\int_{I_r}u(q',s)\d q'\right|.
    \end{align*}
    Thus using \eqref{fol-pde} we get
    \begin{equation}\label{interp-hol-help-for}
        |u(q,t)-u(q,s)| \le 2r\|u_q\|_{C([a,M]\times[0,T])}+\frac{\pi|t-s|}{r}
    \end{equation}
    for every $t,s\in[0,T]$. Taking $r = |t-s|^{1/2}$, for $|t-s|$ small enough we get
    \[
    |u(q,t)-u(q,s)| \le \left(2\|u_q\|_{C([a,M]\times[0,T])}+\pi\right)|t-s|^{1/2}.
    \]
    Together with the gradient bound $u$ is Hölder in both space and time. Now note that by the boundary equations $U=u_q$ is uniformly Hölder on $\partial[a,M]\times[0,T]$. Thus, gathering it all together we have shown that $U$ solving $U_t=\partial_q(aU_q+b)$ where $a$ is positive and bounded, $b$ is bounded, $U$ is bounded and Hölder on the boundary and all of this is uniform in $\lambda$. Thus using standard Hölder estimates we get that $U$ is Hölder on $[a,M]\times[0,T]$. Now using this together with the fact that $u$ is Hölder we finally use the standard Schauder estimates to get that $u\in C^{2+\alpha,1+\alpha/2}([a,M]\times [0,T])$ for some $\alpha$ where $\|u\|_{C^{2+\alpha,1+\alpha/2}([a,M]\times [0,T])}$ is independent of $\lambda$.
    
    To show existence we now use the method of continuity. Let $0<\beta<\alpha$. We define
    \[
    \Lambda = \{\lambda\in[0,1] \ | \ \exists u\in C^{2+\beta,1+\beta/2}([a,M]\times [0,T]) \text{ solving } \eqref{fol-pde} ,v(\cdot,0)=\lambda, v_q(a,\cdot)=v_q(M,\cdot)=0\}
    \]
    which is non-empty since $\{0,1\}\subseteq\Lambda$. Since by the above if the solution exists for some $\lambda$ the $C^{2+\alpha,1+\alpha/2}$ norm is uniformly bounded, $\Lambda$ must be closed by the compact embedding
    $$C^{2+\alpha,1+\alpha/2}([a,M]\times[0,T])\Subset C^{2+\beta,1+\beta/2}([a,M]\times[0,T]).$$
    To prove openness, let $\lambda\in\Lambda$ and $u$ be its corresponding function. Set $h=u-(1-\lambda)u_0-\lambda u_1$. Then $h(\cdot,0)=0$ and $(h/(u_1-u_0))_q=0$ on $\partial[a,M]\times[0,T]$ and hence the boundary conditions are independent of $\lambda$. Set
    \[
    \mathcal{B}= \{h\in C^{2+\alpha,1+\alpha/2}([a,M]\times[0,T]) \ | \ h(\cdot,0)=0, (h/(u_1-u_0))_q=0 \text{ on }  \ \partial[a,M]\times[0,T] \}.
    \]
    We define the map $F:\R\times\mathcal{B}\rightarrow C^{\alpha,\alpha/2}([a,M]\times[0,T])$ as
    \[
    F(\lambda,h) = u_t - a(q,u,u_q,t)u_{qq} - b(q,u,u_q,t)
    \]
    where $u = (1-\lambda)u_0 + \lambda u_1 + h$. The map is $C^1$ and at every solution we have that $D_h F$ is a uniformly parabolic operator with $C^{2+\alpha,1+\alpha/2}$ coefficients and homogeneous Robin conditions. Thus it is an isomorphism and the implicit function theorem gives us the openness of $\Lambda$. This together implies $\Lambda = [0,1]$ and moreover gives us the $C^1$ dependence on $\lambda$. For positivity of $\partial_\lambda u_{\lambda,M}$ note that $z=\partial_\lambda u_{\lambda,M}/(u_1-u_0)$ satisfies the equation of the form
    \[
    z_t=Az_{qq}+Bz_q+Cz
    \]
    with $A>0$, all coefficients bounded and with Neumann condition. Positiveness of $z$ and thus also of $\partial_\lambda u_{\lambda,M}$ follows from the maximal principle. Except for the smoothness this gives us the first part of the theorem. Smoothness will in particular follow from the second part of the theorem.

    Now fix the bounded intervals $I\Subset J\subseteq(q_0,\infty)$ and the solution $u$ as in the statement. Let $\eta:\R\rightarrow[0,1]$ be a smooth cut-off function such that $\supp(\eta)\Subset J$ and $\eta|_{I}=1$. Set $U=u_q$. Then as in \eqref{inter-aux-pde-in-p} $U$ satisfies
    \[
    U_t=aU_{qq} + (a_q + a_{v}U + b_p)U_q + a_pU_q^2
 + b_q + b_vU.
    \]
    Set $V=U\eta$. At a spatial maximum of $V$ with $V=\eta U\ge1$ we have $U\ge1$, $\eta>0$, $U_q=-{U\eta'}/{\eta}$ and $U_{qq}\le({2(\eta')^2}/{\eta^2}-\eta''/\eta)U$. Thus at such a spatial maximum

    \begin{align*}
        V_t \le (2a+a_vU^2)({2(\eta')^2}/{\eta})U-a\eta''U - (a_q + a_{v}U + b_p)U\eta'
 + \eta b_q + b_vV.
    \end{align*}
    By Lemma~\ref{coef-bounds} we can bound the first term by $C(\eta')^2/(\eta U)=C(\eta')^2/V$, the second and third term by $C(|\eta'|+|\eta''|)$ and the fourth and fifth term by $C(1+V)$. At a spatial maximum where $V\ge1$ we thus have
    \[
    V_t\le C(1+V)
    \]
    where $C>0$ depends only on $I$ and $J$. We can do the same with $-U$. Again, a comparison with a solution of the ODE
    $$\varphi'=C(1+\varphi)$$
    then gives us a uniform bound of $|V|=|U|=|u_q|$ on $I\times[0,T]$.

    Now as above we may get \eqref{interp-hol-help-for}. If we fix some $r_0>0$ then
    \[
    |u(q,t)|\le \|u(\cdot,0)\|_{C(I)} + 2r_0\|u_q\|_{C(I\times[0,T])}+\frac{\pi T}{r_0}
    \]
    and thus
    \[
    \|u\|_{C(I\times[0,T])} \le \|u(\cdot,0)\|_{C(I)} + 2r_0\|u_q\|_{C(I\times[0,T])}+\frac{\pi T}{r_0}.
    \]
    We can now use the same argument as above to show that $u$ is Hölder with the norm depending only on $I,J,T$. Now we may use the standard Hölder and Schauder estimates to get smoothness and the estimates that prove the theorem.    
\end{proof}

\section{Potentials}

For a smooth $u:I \times [0,T]\rightarrow\R$ for some interval $I\subseteq[q_0,\infty)$ containing $q_0$ we denote $f[u](q,t)=f(q,u(q,t),u_q(q,t),t)$. We define the potential
\[
P[u](q,t) = \int_{q_0}^qu(r,t)\d r + \int_0^t f[u](q_0,s)\d s.
\]
For a pair of functions $u_0,u_1:I\times[0,T]\rightarrow\R$ with $0<u_1-u_0<1$ set
\[
W=W[u_0,u_1]=P[u_1]-P[u_0].
\]

\begin{remark}
    To motivate the definitions, note that the area between the graphs of $u_0$ and $u_1$ changes by
    \[
    \partial_t\int_{q_0}^q (u_1(r,t)-u_0(r,t)) \d r = (f[u_1]-f[u_0])(q,t) - (f[u_1]-f[u_0])(q_0,t).
    \]
    To isolate the accumulated area at the outer point we defined
    \[
    W(q,t) = \int_{q_0}^q (u_1(r,t)-u_0(r,t))\d r + \int_{0}^t  (f[u_1]-f[u_0])(q_0,s)\d s.
    \]
    We are hoping to prove that the limit of $W(q,t)$ as $q\rightarrow\infty$ stays constant in time, meaning no area comes in from infinity.
\end{remark}

Let $u^\sigma_i$ for $i=0,1$, $\sigma=1,\ldots,N$ be as in Section~\ref{section-new-pde} and let $u^\sigma_{\lambda,M}$ be the interpolation solutions from Theorem~\ref{uniform-est} with $a=q_0$ and $b=\infty$. Denote
$P^\sigma_{\lambda,M}=P[u^\sigma_{\lambda,M}]$ and $W^\sigma=W[u_0^\sigma,u_1^\sigma]$ for each $\sigma=1,\ldots,N$. Finally set $h^\sigma_{\lambda,M}=h^\sigma_{\lambda,M}[u_0,u_1]=\partial_\lambda P^\sigma_{\lambda,M}$. Now we fix some $\sigma$ and omit it as superscript unless otherwise stated. Note that
\[
\partial_qh_{\lambda,M} = \partial_\lambda u_{\lambda,M}, \quad h_t = \partial_\lambda f[u_{\lambda,M}], \quad W(q,t) = \int_0^1 h_{\lambda,M}(q,t)\d \lambda.
\]

It is of key importance that $h_{\lambda,M}$ satisfies the following equation.

\begin{proposition} \label{Dh-0-prop}
    Denote $Y(q,t)=Y_{\lambda,M}(q,t)=\tilde{\X}(q,u_{\lambda,M}(q,t),t)$ and set $\beta = \langle Y_t, \tau\rangle$ where $\tau=\frac{Y_q}{|Y_q|}$ is the unit tangent of $Y$. Set $\mathcal{D}=\partial_t-\partial^2_{ss}-\beta\partial_s$ where $\partial_s = |Y_q|^{-1}\partial_q$.
    Then $$\mathcal{D}h_{\lambda,M} = 0.$$

\end{proposition}

\begin{proof}
    We suppress the indices $\lambda,M$ in this proof. We have $\partial_\lambda Y = (\partial_\lambda u) \tilde{\X}_v$ and $\det(Y_q,\tilde{\X}_v)=1$ by \eqref{coor-det}. Thus $h_s=\det(Y_s,\partial_\lambda Y)$. Thus
    \begin{equation}\label{h-pde-partial-calc}
        \begin{aligned}
        h_{ss}+\beta h_s &= \det(Y_s,\partial_s\partial_\lambda Y) + \det(Y_{ss}+\beta Y_s,\partial_\lambda Y) \\ &=\det(Y_s,\partial_s\partial_\lambda Y) + \det(Y_t,\partial_\lambda Y),
    \end{aligned}
    \end{equation}
    
    where we used the fact that $\mathcal{D}Y=0$ as $Y$ solves the curve shortening flow. The first term on the right side of \eqref{h-pde-partial-calc} can be simplified as
    \[
    \det(Y_s,\partial_s\partial_\lambda Y)=\frac{\det(Y_q,\partial_\lambda Y_q)}{|Y_q|^2}=\partial_\lambda \arg Y_q
    \]
    where we used the fact that if $Z:(a,b)\rightarrow\R^2\backslash\{0\}$ is a differentiable vector field then
    \begin{equation}\label{det-arg-formula}
        \partial_x\arg(Z) = \frac{\det(Z,Z_x)}{|Z|^2}
    \end{equation}
    where $\arg W$ is the locally defined angle of the vector $W$. The second term on the right side of \eqref{h-pde-partial-calc} can be simplified as
    \begin{align*}
        \det(Y_t,\partial_\lambda Y) &=\det(\tilde{\X}_t+u_t\tilde{\X}_v,\partial_\lambda Y) \\
        &= \det(\tilde{\X}_t,\partial_\lambda Y) \\
        &= \det(J\nabla_x\psi(Y,t),\partial_\lambda Y) \\
        &= -\nabla_x\psi(Y,t)\cdot\partial_\lambda Y \\
        &= -\partial_\lambda[\psi(Y,t)].
    \end{align*}
    Thus the proposition follows by noting that
    \[
    h_{ss}+\beta h_s = \partial_\lambda(\arg Y_q-\psi(Y,t)) = \partial_\lambda f[u] = h_t.
    \]
    
\end{proof}

It is difficult to control $h_{\lambda,M}$ itself. Yet we may estimate its average.
\begin{lemma}\label{int-h-estimate-lemma}
    There exists a constant $C=C(u_0,u_1,T,A_0,N, \X)>0$ such that
    \[
    \int_0^1\int_0^T\sup_{q\in[q_0,M]}|h_{\lambda,M}(q,t)|\d t \d\lambda \le C
    \]
    for all sufficiently big $M$.
\end{lemma}

\begin{proof}
    Let $\eta\in C_c^\infty((q_0,q_0+1),[0,\infty))$ such that $\int_{q_0}^{q_0+1}\eta = 1$ and extend it to $[q_0,\infty)$ as zero outside $[q_0,q_0+1)$. We define
    \[
    H_{\lambda,M}(t) = \int_{q_0}^{q_0+1} \eta(r)h_{\lambda,M}(r,t)\d r
    \]
    for $t\in[0,T]$. Since $\partial_qh_{\lambda,M}=\partial_\lambda u_{\lambda,M}>0$ by Theorem~\ref{uniform-est}, for $(q,t)\in [q_0,M]\times[0,T]$ we get
    \begin{align*}
        \left|h_{\lambda,M}(q,t) - H_{\lambda,M}(t)\right| &= \left|\int_{q_0}^{q_0+1}\eta(r)(h_{\lambda,M}(q,t)-h_{\lambda,M}(r,t))\d r \right| \\ &= \left|\int_{q_0}^{q_0+1}\eta(r)\int_r^q\partial_qh_{\lambda,M}(q',t)\d q'\d r \right|\\
        &\le \left|\int_{q_0}^M \partial_\lambda u_{\lambda,M}(q',t)\d q'\right|.
    \end{align*}
    Taking supremum over $q$ and integrating over $\lambda$ we get
    \begin{equation}\label{h-est-lemma-partial-est}
        \int_0^1 \sup_{[q_0,M]}|h_{\lambda,M}(\cdot,t)|\d \lambda \le \int_0^1 |H_{\lambda,M}(t)|\d\lambda+\int_{q_0}^M\left(u_1(q,t)-u_0(q,t)\right)\d q.
    \end{equation}
    The second term on the right side of \eqref{h-est-lemma-partial-est} can be uniformly bounded by Proposition~\ref{integral-to-area} and Proposition~\ref{finite-area-estimate} depending only on $A_0$ and $N$. To bound the first term on the right side of \eqref{h-est-lemma-partial-est} first note that
    $$\partial_t h_{\lambda,M}=\partial_\lambda f[u_{\lambda,M}]=(\partial_\lambda u_{\lambda,M})f_v+(\partial_{\lambda} (u_{\lambda,M})_q)f_p.$$
    Thus
    \begin{align*}
        H_{\lambda,M}'(t)&=\int_{q_0}^q \eta((\partial_\lambda u_{\lambda,M})f_v+(\partial_{\lambda} (u_{\lambda,M})_q)f_p)\d q \\ &= \int_{q_0}^q (\partial_\lambda u_{\lambda,M})(\eta f_v-\partial_q(\eta f_p))\d q.
    \end{align*}
    Now note that by Theorem~\ref{uniform-est} we can bound $\eta f_v-\partial_q(\eta f_p)$ uniformly in $M$ on $[q_0,M]$ and that $\partial_\lambda u_{\lambda,M}>0$. Thus we can bound the first term on the right side of \eqref{h-est-lemma-partial-est} by
    \[
    \int_0^1 |H_{\lambda,M}(t)|\d\lambda \le |H_{\lambda,M}(0)| +Ct.
    \]
    As $H_{\lambda,M}(0)$ is independent of $M$, we can bound this term uniformly, which concludes our lemma.

\end{proof}

\begin{theorem}\label{limit-cons-thm}
    Set
    \[
    L_0 = \int_{q_0}^\infty (u_1(q,0)-u_0(q,0)) \d q < \infty.
    \]
    Then
    \[
    \lim_{q\rightarrow\infty} W(q,t) = L_0
    \]
    uniformly in $t\in[0,T]$.
\end{theorem}
\begin{proof}
    We have $L_0< \infty$ by Proposition~\ref{integral-to-area} and Proposition~\ref{finite-area-estimate}. As $P_{\lambda,M}(q_0,0)=0$ for every $\lambda\in[0,1]$ we have
    $$h_{\lambda,M}(q,0) = \int_{q_0}^q(h_{\lambda,M})_q(q',0)\d q'= \int_{q_0}^q(u_1(q',0)-u_0(q',0))\d q'$$
    for every $q \in [q_0,M]$. Let $\varepsilon>0$. There exists $K>q_0$ such that for every $q\ge K$ we have
    \[
    0 \le L_0 - h_{\lambda,M}(q,0) \le \varepsilon.
    \]
    For $q\ge q_0$ set
    $$\Pi(q) = \bigcup_{t\in[0,T]}\Sigma_q(t),$$
    that is the image of $\Sigma_q(t)$ over all times $t\in[0,T]$. Let $R>0$. By Proposition~\ref{fol-prop} there exists $Q'>K$, such that $d(\Pi(K),\Pi(Q)) > R$ for every $Q\ge Q'$ where for compact sets $K_1,K_2\subseteq\R^2$ we define
    \[
    d(K_1,K_2)=\min_{(x,y)\in K_1\times K_2}d(x,y).
    \]
    Fix $Q\ge Q'$. There exists $H>Q$, such that $d(\Pi(Q),\Pi(H)) > R$. Now choose $M>H$ big enough so that Lemma~\ref{int-h-estimate-lemma} holds. Now set
    $$h^+_{\lambda,M}=(h_{\lambda,M}-L_0)-\varepsilon, \quad h^-_{\lambda,M}=-(h_{\lambda,M}-L_0)-\varepsilon$$
    on $[K,H]\times[0,T]$. Now fix $t_0\in[0,T]$ and let $\chi$ be the cut-off function from Proposition~\ref{appendix-csf-cut-off}, setting
    $$x=Y_{\lambda,M}(Q,t_0)=\tilde{\X}(Q,u_{\lambda,M}(Q,t_0),t_0).$$
    Then by construction $\chi(Q,t_0)=1$, $\chi h_{\lambda,M}^\pm\le0$ at $t=0$ and at the endpoints $q=K$ and $q=H$ and $\mathcal{D}h^\pm_{\lambda,M}=0$ by Proposition~\ref{Dh-0-prop}. Thus we can apply Proposition~\ref{appendix-csf-cut-off} to $h^\pm_{\lambda,M}$ to get
    \[
    |h_{\lambda,M}(Q,t_0)-L_0| - \varepsilon \le \frac{28}{R^2}\int_0^{t_0}\sup_{[K,H]}|h_{\lambda,M}(\cdot,s)-L_0|\d s.
    \]
    Integrating over $\lambda$ we get
    \[
    |W(Q,t_0)-L_0| \le \varepsilon + \frac{28}{R^2}\int_0^1\int_0^{t_0}\sup_{[K,H]}|h_{\lambda,M}(\cdot,s)-L_0|\d s\d\lambda \le \varepsilon + \frac{C}{R^2},
    \]
    where we used Lemma~\ref{int-h-estimate-lemma}. This estimate holds for every $Q\ge Q'$ and $t_0\in[0,T]$. Taking sufficiently big $R$ so that $\frac{C}{R^2}\le\varepsilon$, we get that there exists $Q'>K$, such that $|W(Q,t)-L_0| \le 2\varepsilon$ for all $Q\ge Q'$ and $t\in[0,T]$. Thus $\lim_{q\rightarrow\infty} W(q,t) = L_0$ uniformly in $t\in[0,T]$.

\end{proof}

Write
\[
A_t(q) = \text{Area}(X(\gamma^1(\cdot,t), \ldots ,\gamma^N(\cdot,t))\cap D_q(t)).
\]

\begin{proposition}\label{area-dif-to-W-prop}
    For $q\ge q_0$ we have
    \[
    A_t(q)-A_0(q) = (n-2)\pi t + \sum_{\sigma=1}^N (W^\sigma(q,t)-W^\sigma(q,0)).
    \]
\end{proposition}

\begin{proof}
    We have
    \begin{equation}\label{W-der-form}
        W_q(q,t) = f[u_{1}](q,t)-f[u_{0}](q,t).
    \end{equation}
    for $q \in [q_0,M]$.
    
    Set $X(q,t) = X(\gamma^1(\cdot,t), \ldots ,\gamma^N(\cdot,t))\cap D_q(t)$. Note that $\partial X(q,t)$ consists of $N$ arcs that are subsets of $\Sigma_q(t)$ and of $N$ arcs $\gamma^\sigma(\R,t)\cap \overline{D}_q(t)$. To calculate $\partial_tA_t(q)$ we need to calculate the sum of the exterior angles of $\partial X(q,t)$ where $\Sigma_q(t)$ intersects $\gamma^i$ for $i = 1,\ldots,N$. Traversing the boundary counter-clockwise Those angles are either $f[u^\sigma_1]$ or $\pi-f[u^\sigma_0]$ depending on which side of $\gamma^\sigma(\R,t)\cap \overline{D}_q(t)$ we are on (the sketch of this can be seen in Figure~\ref{fig-turns}). Thus
    \[
    \partial_tA_q(t) = -2\pi + \sum_{\sigma = 1}^N (\pi + f[u^\sigma_1]-f[u^\sigma_0]) = (N-2)\pi + \sum^N_{\sigma = 1}W^\sigma_t(q,t)
    \]
    by \eqref{W-der-form}. The result follows by integration.

    \begin{figure}[htbp]\label{fig-turns}
    \centering
    \includegraphics[width=0.75\textwidth]{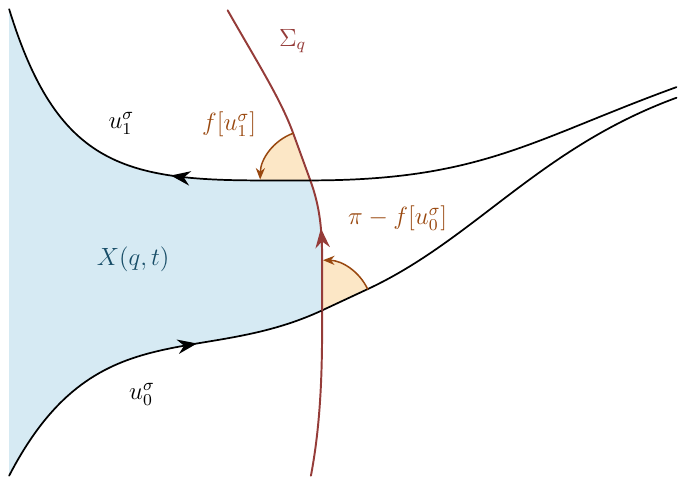}
    \caption{Sketch of the exterior angles.}
\end{figure}
    
\end{proof}

\begin{proof}[Proof of Theorem~\ref{ar-con-th}]
Suppose first that $\gamma^i$ are smooth for all $i=1,\ldots,N$. Then
\[
A(\gamma^1(\cdot,t),\ldots,\gamma^N(\cdot,t)) - A_0= \lim_{q\rightarrow\infty} (A_t(q)-A_0(q)) = (N-2)\pi t
\]
where we used Proposition \ref{area-dif-to-W-prop} and Theorem \ref{limit-cons-thm}.

Now suppose that $\gamma^i$ may be locally-Lipschitz for all $i=1,\ldots,N$. Let $\varepsilon>0$. Then for all small enough $\varepsilon$, by \cite[Theorem 1.2]{bajuk} there exist uniformly-proper embedded smooth solutions $\eta^i:\R\times[0,\varepsilon]\rightarrow\R^2$ to \eqref{csf-eq1} with $\eta^i_0=\eta^i(\cdot,0)$ such that
\begin{itemize}
    \item $\eta^i_0(\R)$ lies in the component of $\R^2\backslash \gamma^i_0(\R)$ that does not contain $X(\gamma^1_0, \ldots ,\gamma^N_0)$ for every $i=1,\ldots,N$,
    \item $\gamma^i(\cdot,t)$ and $\eta^i(\cdot,t)$ do not intersect for every $t\in[0,\varepsilon]$ for every $i=1,\ldots,N$,
    \item $A(\eta^1_0, \ldots ,\eta^N_0) \le A(\gamma^1_0, \ldots ,\gamma^N_0) + \varepsilon$.
\end{itemize}
Note that since $\gamma^i(\cdot,t)$ are pairwise non-intersecting so are $\eta^i(\cdot,t)$. Thus by the smooth case we have
\begin{align*}
    A(\gamma^1(\cdot,t), \ldots ,\gamma^N(\cdot,t)) &\le A(\eta^1(\cdot,t), \ldots ,\eta^N(\cdot,t)) \\ 
    &= A(\eta^1_0, \ldots ,\eta^N_0) + (N-2)\pi t \\ &\le A(\gamma^1_0, \ldots ,\gamma^N_0) + (N-2)\pi t + \varepsilon
\end{align*}
for all $t\in[0,\varepsilon]$. Note that $\gamma^i(\cdot,t)$ are all smooth for $t>0$ and thus
\[
A(\gamma^1(\cdot,t), \ldots ,\gamma^N(\cdot,t)) \le A(\gamma^1_0, \ldots ,\gamma^N_0) + (N-2)\pi t + \varepsilon
\]
for all $t\in [0,T]$ by the smooth case. Taking $\varepsilon\rightarrow0$ we thus get
\[
A(\gamma^1(\cdot,t), \ldots ,\gamma^N(\cdot,t)) \le A(\gamma^1_0, \ldots ,\gamma^N_0) + (N-2)\pi t
\]
for all $t\in [0,T]$.

For the lower bound again take $\varepsilon>0$. For all small enough $\varepsilon$ there exists a compact embedded smooth solution $\eta:\S^1\times[0,\varepsilon]\rightarrow\R^2$ to \eqref{csf-eq1} with $\eta_0=\eta(\cdot,0)$ such that
\begin{itemize}
    \item $\eta_0(\S^1)\subseteq X(\gamma^1_0, \ldots ,\gamma^N_0)$,
    \item $A(\eta_0) > A(\gamma^1_0, \ldots ,\gamma^N_0)-\varepsilon$
\end{itemize}
where for a compact embedded loop $\rho$ we define $A(\rho)$ the area of the bounded component of $\R^2\backslash\rho(\S^1)$.
Then
\[
A(\gamma^1(\cdot,t), \ldots ,\gamma^N(\cdot,t)) \ge A(\eta(\cdot,t)) = A(\eta_0) - 2\pi t \ge A(\gamma^1_0, \ldots ,\gamma^N_0)-2\pi t -\varepsilon
\]
for all $t\in[0,\varepsilon]$. In particular
\begin{equation*}
    A(\gamma^1(\cdot,t), \ldots ,\gamma^N(\cdot,t))\ge A(\gamma^1_0, \ldots ,\gamma^N_0)-2\pi \varepsilon -\varepsilon
\end{equation*}
for all $t\in[0,\varepsilon]$. Since again $\gamma^i(\cdot,t)$ are all smooth for $t>0$ we get 
\[
A(\gamma^1(\cdot,t), \ldots ,\gamma^N(\cdot,t))\ge A(\gamma^1_0, \ldots ,\gamma^N_0)-2\pi \varepsilon -\varepsilon + (N-2)\pi (t-\epsilon)_+
\]
for all $t\in [0,T]$ by the smooth case. Taking $\varepsilon\rightarrow0$ we get
\[
A(\gamma^1(\cdot,t), \ldots ,\gamma^N(\cdot,t)) \ge A(\gamma^1_0, \ldots ,\gamma^N_0) + (N-2)\pi t
\]
for all $t\in [0,T]$ which finishes the proof.

\end{proof}

\section{Proofs of corollaries}

\begin{proof}[Proof of Theorem~\ref{max-time-ex-thm}]
    We use the same reasoning as in \cite[Proposition 3.3]{chou1998shortening}. Take any $\varepsilon>0$ small enough. By \cite[Theorem 1.1]{bajuk} such a solution $\gamma$ exists on $[0,T_1]$ where we set $T_1=A_0/(2\pi)-\varepsilon/2$. We can extend the flow by starting the flow again with initial data $\gamma(\cdot,T_2)$ to get the flow to exist on $[0,T_2]$ where $T_2=A_1/(2\pi)-\varepsilon/2^2$ where $A_1 = A_0-\pi T_1$ by Theorem~\ref{ar-con-th}. Continuing this for $T_i$, $i\in\N$, we can show that $$\lim_{i\rightarrow\infty}T_i = A_0/\pi$$
    which finished the proof.
\end{proof}

\begin{proof}[Proof of Theorem~\ref{uniqueness-theorem}]
    Suppose that $\gamma^1(\R,t_0)\ne \gamma^2(\R,t_0)$ for some $t_0 \in (0,T]$. Then the set $\R^2\backslash(\gamma^1(\R,t_0)\cup \gamma^2(\R,t_0))$ must have at least 3 connected components. Denote any three different components of this set by $U_1$, $U_2$, $U_3$. Let $0<\varepsilon< \min_{i\in\{1,2,3\}}\{\text{Area}(U_i)\}$.

    Assume first that the curve $\gamma_0$ splits $\R^2$ into two domains of infinite area. Let $\eta^1_0, \eta^2_0:\R\rightarrow\R^2$ be smooth proper embedded curves that are mutually non-intersecting such that $A(\eta^1_0,\eta^2_0)<\varepsilon$ and $\gamma_0(\R)\subseteq X(\eta^1_0,\eta^2_0)$. By \cite[Theorem 1.2]{bajuk} there exist uniformly-proper embedded solutions $\eta^1, \eta^2:\R\times[0,T]\rightarrow\R^2$ to \eqref{csf-eq1} with $\eta^i_0=\eta^i(\cdot,0)$ for $i=1,2$ such that $\eta^i(\cdot,t)$ is mutually non-intersecting with both $\gamma^1(\cdot,t)$ and $\gamma^2(\cdot,t)$ for all $t\in[0,T]$ for $i=1,2$. Thus at least one of the components $U_1$, $U_2$, $U_3$ must be completely contained in $X(\eta^1(\cdot,t_0),\eta^2(\cdot,t_0))$ and denote one of those components with $U$. Then
    \[
    0 < \text{Area}(U) \le A(\eta^1(\cdot,t_0),\eta^2(\cdot,t_0)) \le \varepsilon
    \]
    by Theorem \ref{ar-con-th} which is a contradiction.

    Now assume that $A(\gamma_0) < \infty$. Then $T< A(\gamma_0)/\pi$ by Theorem \ref{max-time-ex-thm}.  Suppose first that $t_0 \in (0,A_0/(4\pi))$. Thus for at least one of the components $U_1$, $U_2$, $U_3$  it must hold that either $U_i\cap X(\gamma^1(\cdot,t_0)) = \emptyset$ or $U_i\cap X(\gamma^2(\cdot,t_0)) = \emptyset$. Denote one such component as $U$ and without loss of generality assume $U\cap X(\gamma^1(\cdot,t_0)) = \emptyset$. Let $\varepsilon>0$ and let $\eta_0:\R\rightarrow\R^2$ be smooth proper embedded curve such that $A(\eta_0,\gamma_0)<\varepsilon$ and $\eta_0(\R)\subseteq X(\gamma_0)$. By \cite[Theorem 1.2]{bajuk} there exists uniformly-proper embedded solution $\eta:\R\times[0,A_0/(4\pi))\rightarrow\R^2$ to \eqref{csf-eq1} with $\eta_0=\eta(\cdot,0)$ such that $\eta(\cdot,t)$ is pairwise non-intersecting with both $\gamma^1(\cdot,t)$ and $\gamma^2(\cdot,t)$ for all $t\in[0,T]\cap[0,A_0/(4\pi))$. Then $U\subseteq X(\gamma^1(\cdot,t_0),\eta(\cdot,t_0))$ and thus
    \[
    0 < \text{Area}(U) \le A(\gamma^1(\cdot,t_0),\eta(\cdot,t_0)) = \varepsilon
    \]
    by Theorem \ref{ar-con-th} which is a contradiction. Thus $\gamma^1(\R,t)=\gamma^2(\R,t)$ for all $t\in[0,T]\cap[0,A_0/(4\pi)]$. If $A_0/(4\pi)<T$, we can iterate this process by starting again from $\gamma^1(\cdot,A_0/(4\pi))$. Iterating this proves the assertion.
\end{proof}

\begin{proof}[Proof of Theorem~\ref{avoidance-principle}]
     If $A(\gamma^i_0)=\infty$ for $i=1,2$, then by \cite[Theorem 1.2]{bajuk} there exists a uniformly-proper embedded solution $\hat{\gamma}^2:\R\times[0,T]\rightarrow\R^2$ to \eqref{csf-eq1} with ${\gamma}^2_0=\hat{\gamma}^2(\cdot,0)$ such that $\gamma^1(\cdot,t)$ and $\hat{\gamma}^2(\cdot,t)$ are mutually non-intersecting for all $t\in[0,T]$. By Theorem \ref{uniqueness-theorem} $\hat{\gamma}^2(\R,t)=\gamma^2(\R,t)$ for every $t\in[0,T]$ and the result follows. If at least one of the $A(\gamma^1_0)$ and $A(\gamma^2_0)$ is finite then we can use the same argument to get that they must not intersect on $[0,T]\cap[0,\min\{A(\gamma^1_0),A(\gamma^2_0)\}/(4\pi))$ and as before, iterating gives us the full result.
 \end{proof}

 \begin{proof}[Proof of Theorem~\ref{improved-area-conservation-th}]
     The curves $\gamma^i(\cdot,t)$ are pairwise non-intersecting for all $t\in[0,T]$ by  Theorem~\ref{avoidance-principle}. Thus the theorem follows from Theorem~\ref{ar-con-th}.
\end{proof}

\appendix

\section{Foliation of the plane}

\begin{lemma}\label{appendix-foliation}
    Suppose we have $N$ proper smooth embedded pairwise-disjoint curves $\gamma_i:\R\rightarrow\R^2$, $i=1,\ldots,N$. Outside of a compact set $K$, there exists a foliation of $\R^2$ with nested Jordan curves such that each of the curves intersects each $\gamma_i(\R)$ exactly twice and transversely. We can parametrize the Jordan curves by their enclosed area.

    More precisely, there exists a smooth map $Z:[q_0, \infty)\times\S^1\rightarrow\R^2$ such that
    \begin{itemize}
        \item $Z((q_0,\infty),\S^1)=\R^2\backslash K$ and $Z(\cdot,\cdot)$ is a diffeomorphism onto its image,
        \item the curves $Z(q,\S^1)$ are the mentioned nested Jordan curves and enclose a set of area $q$ for all $q>q_0$.
    \end{itemize}
\end{lemma}

\begin{proof}
By the planar Schoenflies theorem, in the finite families formulation  stated by \cite[§1.a]{roux2012introduction}, there exists a homeomorphism between $\R^2$ and the open disc $\D$, that maps the curves $\gamma_i(\R)$ into straight open chords. To improve the map into a diffeomorphism first cut both surfaces along the curves and the corresponding chords and first smooth the homeomorphism along the cut surfaces as in \cite[proof of Theorem~B]{hatcher2013kirby}. Now using compatible collar neighborhood of the boundary of the cut surfaces we can put the diffeomorphisms into a product form with the same boundary parametrization. Now we can glue the diffeomorphisms between the cut surfaces into a global diffeomorphism between $\R^2$ and $\D$ and let $F:\R^2\rightarrow\D$ be the resulting diffeomorphism. 

There exists $0<r_0<1$ so that for each $0<r_0\le r<1$, $\partial B_r$ intersects each chord $F(\gamma_i(\R))$ exactly twice. This gives us a smooth foliation $Z':[r_0,1)\times\S^1\rightarrow\R^2$ outside of $F^{-1}(\overline{B}_{r_0})$ defined as $Z(r,z)=F^{-1}(re^{2\pi iz})$ where $z\in\R/\Z=\S^1$. Let $q(r)$ be the area of the set enclosed by $Z(r,\S^1)$. Then $q$ is smooth with $q'>0$ and tends to infinity as $r\rightarrow 1$. Thus, reparameterization $Z(q,z)=Z'(r(q),z)$ is the desired foliation.

\end{proof}

\section{Parabolic comparison and estimates}

\begin{lemma}\label{appendix-simple-max-pr}
    Let $a\in C([R,\infty)\times[0,T])$ for some $R\in \R$, $T>0$ such that 
    \[
    0\le a(\cdot,\cdot) \le C
    \]
    for some constant $C>0$. Let $w \in C([R,\infty)\times[0,T])\cap C^{2,1}((R,\infty)\times(0,T])$ be bounded above and satisfy
    \[
    w_t \le aw_{xx}, \quad w(\cdot,0)|_{[R,\infty)} \le 0, \quad w(R,\cdot)|_{[0,T]}\le 0.
    \]
    Then $w\le 0$.
\end{lemma}

\begin{proof}
    Let $\delta>0$ and set
    \[
    w_\delta(x,t) = w(x,t) - \delta((x-R)^2+3Ct).
    \]
    Then
    \begin{equation}\label{max-pr-delta}
        (\partial_t-a\partial_{xx})w_\delta \le - \delta(3C-2a) < 0.
    \end{equation}
    As $w$ is bounded from above, $w_\delta(x,t)\rightarrow-\infty$ as $x\rightarrow\infty$ uniformly in $t\in[0,T]$. Thus if $w_\delta$ is positive at some point, then it achieves a positive maximum in the spatial interior and at positive time which is a contradiction with \eqref{max-pr-delta}. Letting $\delta\rightarrow0$ finishes the proof.
\end{proof}

The following proposition adapts a radial cut-off calculation of Ecker-Huisken \cite[proof of Theorem~3.1]{ecker1991interior}.

\begin{proposition}\label{appendix-csf-cut-off}
    Let a smooth regular curve $Y:[a,b]\times[0,T]\rightarrow\R^2$ solve the curve shortening flow, i.e. $Y_t =\kappa\nu+\beta\tau$ for some $\beta\in C^\infty([a,b]\times[0,T])$, where $\kappa$, $\nu$, $\tau$ are the curvature, the normal and the tangent of $Y$. Set $\mathcal{D}=\partial_t-\partial^2_{ss}-\beta\partial_s$ where $\partial_s = |Y_q|^{-1}\partial_q$ and fix some $R>0$ and $x\in\R^2$. Let
    \[
    \chi(q,t) = (1-|Y(q,t)-x|^2/R^2)_+^2
    \]
    where $r_+ = \max\{r,0\}$. Finally, suppose that $w\in C^{2,1}([a,b]\times[0,T])$, $\mathcal{D}w\le0$ and $\chi w\le0$ at $t=0$ and both endpoints for all $t\in[0,T]$. Then
    \[
    \sup_{[a,b]}(\chi w)_+(\cdot,t)\le \frac{28}{R^2}\int_0^t\sup_{[a,b]}w_+(\cdot,s)\d s.
    \]
\end{proposition}

\begin{proof}
    Note that for functions $f$, $g$ we have $\mathcal{D}(fg)=(\mathcal{D}f)g+f\mathcal{D}g-2f_sg_s$.  We have $\mathcal{D}Y=0$ and thus
    \[
    \mathcal{D}|Y-x|^2 = 2(Y-x)\cdot\mathcal{D}Y-2|Y_s|^2 = -2.
    \]
    Set $\phi=1-|Y(q,t)-x|^2/R^2$. Then on $\{\chi > 0\}$, that is where $|Y(q,t)-x|<R$, we have $0<\phi\le1$, $\mathcal{D}\phi =2/R^2$ and $|\phi_s| = \frac{2}{R^2}|Y_s\cdot(Y-x)|\le 2/R$. Thus on $\{\chi > 0\}$ we have
    \[
    \mathcal{D}\chi + 2|\chi_s|^2/\chi = 2\phi\mathcal{D}\phi - 2|\phi_s|^2 +8|\phi_s|^2 \le 28/R^2. 
    \]
    At a positive maximum of $w\chi$ we have $w_s=-w\chi_s/\chi$. Thus there
    \[
    \mathcal{D}(w\chi) = \chi\mathcal{D}w+w\left(\mathcal{D}\chi+2|\chi_s|^2/\chi\right) \le \frac{28}{R^2}\sup_{[a,b]}w_+(\cdot,t)
    \]
    where we also used $\mathcal{D}w\le 0$. For $\varepsilon>0$ suppose that
    \[
    \chi w-\frac{28}{R^2}\int_0^t\sup_{[a,b]}w_+(\cdot,s)\d s-\varepsilon t
    \]
    achieves a positive maximum. In this case it needs to be achieved on $(a,b)\times(0,T]$ and
    \[
    0\le \mathcal{D}\left(\chi w-\frac{28}{R^2}\int_0^t\sup_{[a,b]}w_+(\cdot,s)\d s-\varepsilon t\right) \le -\varepsilon
    \]
    which gives a contradiction. Letting $\varepsilon$ go to 0 proves the proposition.
    
\end{proof}


\medskip
\noindent\textit{Tool use statement:} The problems considered are due to the author. The proof of the main theorem, that is Theorem~\ref{ar-con-th}, was done in full by the commercially available ChatGPT models after an initial proof suggestion. The proof was digested with the help of AI by the author and rewritten. All of the theorems that come as corollaries were done independently. AI was also used to proofread the text and generate figures after providing it a sketch and instructions. The author takes full responsibility for the correctness of the paper.

\medskip
\noindent\textit{Support:} The author gratefully acknowledges the financial support of
the University of Warwick.


\printbibliography

@misc{bajuk,
  author     = {Bajuk, Žan},
  title      = {Existence of non-compact curve shortening flow},
  year       = {2026},
  eprint     = {2612.39588},
  eprinttype = {arxiv}
}

@article{chou1998shortening,
  title={Shortening complete plane curves},
  author={Chou, Kai-Seng and Zhu, Xi-Ping},
  journal={Journal of Differential Geometry},
  volume={50},
  number={3},
  pages={471--504},
  year={1998},
  publisher={Lehigh University}
}

@article{gage1986heat,
  title={The heat equation shrinking convex plane curves},
  author={Gage, Michael and Hamilton, Richard S},
  journal={Journal of Differential Geometry},
  volume={23},
  number={1},
  pages={69--96},
  year={1986},
  publisher={Lehigh University}
}

@article{grayson1987heat,
  title={The heat equation shrinks embedded plane curves to round points},
  author={Grayson, Matthew A},
  journal={Journal of Differential Geometry},
  volume={26},
  number={2},
  pages={285--314},
  year={1987},
  publisher={Lehigh University}
}

@phdthesis{peachey2022geometric,
  title={Geometric flows without boundary data at infinity},
  author={Peachey, Luke Thomas},
  year={2022},
  school={University of Warwick}
}

@article{ecker1991interior,
  title={Interior estimates for hypersurfaces moving by mean curvature},
  author={Ecker, Klaus and Huisken, Gerhard},
  journal={Inventiones mathematicae},
  volume={105},
  number={1},
  pages={547--569},
  year={1991}
}

@phdthesis{sobnack2024geometric,
  title={Geometric regularity properties of the Curve Shortening Flow},
  author={Sobnack, Arjun},
  year={2024},
  school={University of Warwick}
}

@article{hatcher2013kirby,
  title={The Kirby torus trick for surfaces},
  author={Hatcher, Allen},
  journal={L'Enseignement Mathematique},
  volume={72},
  number={1-2},
  pages={161},
  year={2026},
  publisher={European Mathematical Society (EMS)}
}

@misc{roux2012introduction,
  author     = {Le Roux, Frédéric},
  title      = {An introduction to {Handel}'s
                homotopy {Brouwer} theory},
  year       = {2012},
  eprint     = {1208.0985},
  eprinttype = {arxiv}
}




\end{document}